\documentclass[10pt]{article}%

\usepackage{ed}

\usepackage{tikz}
\usepackage{pgf}
\usepackage[T1]{fontenc}
\usepackage{lmodern,amsmath,amssymb}
\usetikzlibrary{arrows.meta,decorations.markings}
\usepackage{xfrac}    

\usepackage{faktor}
\usepackage{soul}
\setstcolor{red}
\setulcolor{red}

\usepackage{rotating} 

\usepackage{mathrsfs}
\DeclareMathAlphabet{\mathpzc}{OT1}{pzc}{m}{it}

\usepackage{color}
\usepackage{amsmath}
\usepackage{graphicx}
\usepackage{graphics}
\usepackage{float}
\usepackage{amsfonts}
\usepackage{amssymb,bbm}%
\usepackage{latexsym}
\usepackage{psfrag}
\usepackage{subfigure}
\usepackage{accents}

\newtheorem{theorem}{Theorem}[section]
\newtheorem{corollary}[theorem]{Corollary}
\newtheorem{definition}[theorem]{Definition}
\newenvironment{proof}[1][Proof]{\noindent \emph{#1.} }
{\hfill \ \rule{0.5em}{0.5em}}
\newtheorem{lemma}[theorem]{Lemma}
\newtheorem{proposition}[theorem]{Proposition}

\numberwithin{equation}{section}
\numberwithin{table}{section}
\numberwithin{figure}{section}

\usepackage[a4paper]{geometry}
\newtheorem{remark}[theorem]{Remark}
\newtheorem{example}[theorem]{Example}

\newcommand{\cH}{{\cal H}}

\newcommand{\cL}{{\cal L}}
\newcommand{\cP}{{\cal P}}

\newcommand{\cR}{{\cal R}}

\newcommand{\cT}{{\cal T}}

\newcommand{\cV}{{\cal V}}

\newcommand{\cY}{{\cal Y}}

\newcommand{\cZ}{{\cal Z}}

    \newcommand\quotient[2]{
        \mathchoice
            {
                \text{\raise1ex\hbox{$#1$}\Big/\lower1ex\hbox{$#2$}}%
            }
            {
                #1\,/\,#2
            }
            {
                #1\,/\,#2
            }
            {
                #1\,/\,#2
            }
    }

\newcommand{\beq}{\begin{equation}}
\newcommand{\eeq}{\end{equation}}
\newcommand{\beqs}{\begin{equation*}}
\newcommand{\eeqs}{\end{equation*}}
\newcommand{\bit}{\begin{itemize}}
\newcommand{\eit}{\end{itemize}}
\newcommand{\ben}{\begin{enumerate}}
\newcommand{\een}{\end{enumerate}}
\newcommand{\bal}{\begin{align}}
\newcommand{\eal}{\end{align}}
\newcommand{\bals}{\begin{align*}}
\newcommand{\eals}{\end{align*}}
\newcommand{\bse}{\begin{subequations}}
\newcommand{\ese}{\end{subequations}}
\newcommand{\bpr}{\begin{proposition}}
\newcommand{\epr}{\end{proposition}}
\newcommand{\bre}{\begin{remark}}
\newcommand{\ere}{\end{remark}}
\newcommand{\bpf}{\begin{proof}}
\newcommand{\epf}{\end{proof}}
\newcommand{\ble}{\begin{lemma}}
\newcommand{\ele}{\end{lemma}}
\newcommand{\bco}{\begin{corollary}}
\newcommand{\eco}{\end{corollary}}
\newcommand{\bex}{\begin{example}}
\newcommand{\eex}{\end{example}}
\newcommand{\bth}{\begin{theorem}}
\newcommand{\enth}{\end{theorem}}

\def\XXint#1#2#3{{\setbox0=\hbox{$#1{#2#3}{\int}$}
     \vcenter{\hbox{$#2#3$}}\kern-.5\wd0}}

\usepackage{hyperref}
\counterwithin{figure}{section}
\definecolor{myblue}{rgb}{0,0,0.6}
\hypersetup{colorlinks=true,linkcolor=myblue,citecolor=myblue,filecolor=myblue,urlcolor=myblue}

\allowdisplaybreaks[4]

\newcommand{\tfa}{\text{ for all }}

\newcommand{\vertiii}[1]{{\left\vert\kern-0.25ex\left\vert\kern-0.25ex\left\vert #1
    \right\vert\kern-0.25ex\right\vert\kern-0.25ex\right\vert}}

\definecolor{jwcol}{RGB}{27, 137, 18}  

\definecolor{dalcol}{rgb}{0.8,0,0}

\definecolor{escol}{rgb}{0,0,0.8}
\definecolor{estcol}{rgb}{0,0.5,0}
\definecolor{esnewcol}{rgb}{0,0.5,0}

\newcommand{\supp}{\operatorname{supp}}

\newcommand{\tr}{{\rm tr}}
\newcommand{\start}{{\rm st}}

\newcommand{\e}{\epsilon}

\newcommand{\mc}[1]{\mathcal{#1}}

\newtheorem{informaltheorem}[theorem]{Informal Theorem}

\makeatletter
\newcommand{\settheoremtag}[1]{
  \let\oldthetheorem\thetheorem
  \renewcommand{\thetheorem}{#1}
  \g@addto@macro\endtheorem{
    \addtocounter{theorem}{-1}
    \global\let\thetheorem\oldthetheorem}
  }
\makeatother

\usetikzlibrary{positioning}
\usepackage{lscape}

\definecolor{jeffColor}{RGB}{102, 0, 204}

\title{Frequency-explicit error analysis for the Helmholtz FEM with a Cartesian PML }
\author{
Jeffrey~Galkowski\thanks{Department of Mathematics, University College London, London, WC1H 0AY, UK,   \tt J.Galkowski@ucl.ac.uk}
}
\date{\today}

\begin{document}
\maketitle

\begin{abstract}
We consider the $h$-, $p-$, and $hp$-versions of the finite element method (FEM) applied to Helmholtz scattering problems with wavenumber $k\gg 1$, the radiation condition approximated by a Cartesian PML, and scatterer consisting of arbitrary Dirichlet, Neumann, or transparent obstacles and variable wave speeds. We prove i) the natural error bounds for $h$-FEM with any polynomial degree in the \emph{preasymptotic regime}, and (ii) if the boundary of the scatter, $\partial\Omega_-$, and any interfaces, $\Gamma_{\rm p}$ are Gevrey regular, all coefficients are Gevrey regular at $\partial\Omega_-\cup\Gamma_{\rm p}$ together with their normal derivatives, and the solution operator is polynomial bounded in $k$ then both the $hp$- and $p$-FEM are quasioptimal whenever $(hk/p)$ is sufficiently small and $p\geq 1+\e \log (1+k)$. 
\end{abstract}



\section{Introduction}

Since the work of Berenger~\cite{Be:94}, perfectly matched layers (PMLs) have become a standard tool in the numerical simulation of frequency-domain wave problems. This method approximates the solution of a scattering problem in an unbounded domain by making a complex change of variables in a layer away from the region of interest and truncating the problem with a zero Dirichlet condition. 

Cartesian PML, where the complex change of variables happens separately in each coordinate and the domain is truncated to a rectangle, is an especially popular way of implementing a PML in practice. Building on work of \cite{Ki:09, KiPa:10, KiPa:10a},~\cite{AGS3} recently proved that for scattering by general perturbations of the Laplacian including sound soft, sound hard, and transparent obstacles the error between the solution of the Cartesian PML problem and the corresponding scattering problem is exponentially small in the frequency, the PML width, and the scaling strength simultaneously. 

The purpose of this paper is to study the $h$-, $p-$, and $hp-$ versions of the finite element method (FEM) applied to such problems, thereby providing a complete analysis of the error between the FEM solution and the scattered solution.

The first result of this paper concerns the $h$-FEM for arbitrary, fixed polynomial degree $p$. 
\begin{informaltheorem}[$h$-FEM preasymptotic error estimates]
\label{itheorem}
Consider a Helmholtz scattering problem with sound soft, sound hard, and transparent obstacles with variable wavespeed and
$C^{p}$ type regularity. Let $\rho(k)$ denote the norm of the solution operator, and suppose that the Sommerfeld radiation condition is approximated with a Cartesian PML.  Then, for all $p\geq 1$,  there is $C>0$ such for
\begin{equation}
\label{e:informalThreshold}
(hk)^{2p}\rho(k)\leq C^{-1}
\end{equation}
 the Galerkin solution, $u_h$, exists, is unique, and satisifes
\begin{equation}
\label{e:informalError}
\|u_h-u\|_{H_k^1}\leq C(1+(hk)^{p}\rho(k))\min_{w_h\in\mc{V}_{\mc{T}}^p}\|u-w_h\|_{H_k^1},
\end{equation}
where $\mc{V}_{\mc{T}}^p$ denotes the space of piecwise polynomials of degree $p$ and 
$$
\|u\|_{H_k^1}^2:= \|u\|_{L^2}^2+\|k^{-1}\nabla u\|_{L^2}^2. 
$$
\end{informaltheorem}

The second result of the paper concerns the $p$- and $hp$-FEM, where the polynomial degree is allowed to grow with $k$.

\begin{informaltheorem}[$p$- and $hp$-FEM quasioptimality]
\label{itheorempfem}
Consider a Helmholtz scattering problem with sound soft, sound hard, and transparent obstacles having variable wave speed, smooth coefficients, such that scatterer boundaries and interfaces are Gevrey regular, and the coefficients are Gevrey regular at these boundaries, assume further that $\rho(k)\leq C_Nk^N$ for some $C_N,N>0$, and that the Sommerfeld radiation condition is approximated with a Cartesian PML.  Then for all $\e>0$ there is $C>0$ such that for
\begin{equation}
\label{e:pInformalThreshold}
\frac{hk}{p}\leq C^{-1},\qquad p\geq 1+\e \log (1+k)
\end{equation}
the Galerkin solution, $u_h$, exists, is unique, and satisfies
\begin{equation}
\label{e:qo}
\|u_h-u\|_{H_k^1}\leq C\min_{w_h\in\mc{V}_{\mc{T}}^p}\|u-w_h\|_{H_k^1}.
\end{equation}
\end{informaltheorem}

\medskip

\noindent {\bf Context and novelty of Informal Theorems~\ref{itheorem} its rigorous analog Theorem~\ref{t:mainhFEM} }

\smallskip

The threshold `$(hk)^{2p}\rho(k)$ sufficiently small' for controllably small relative error was first identified in constant coefficient 1-d problems, where $\rho(k)\sim k$, in~\cite{Ihlen,Ihlen2}. This threshold together with the estimate~\eqref{e:informalError} was then rigorously proved for interior impedance problems with globally $C^{p,1}$ coefficients~\cite{du2015preasymptotic,Pe:20} and finally for general Helmholtz problems with $C^{p,1}$-type regularity~\cite{GS3}. However, all of these results require all boundaries and interfaces to be $C^{p,1}$. In particular they do \emph{not} allow for truncation to a rectangle. 

Very recently, there have been a number of works~\cite{DuFEM,wang2026wavenumber,YouFEM} considering $h$-FEM analysis for Cartesian (or uniaxial) PMLs truncated to a rectangle. The latest result~\cite[Theorem 4.7]{YouFEM} provide preasymptotic error estimates of the same form as those in Informal Theorem~\ref{itheorem} for Cartesian PML truncated to a box with scattering by $C^{1,1}$, sound-soft, star-shaped obstacles and constant wave-speed. The analysis there crucially relies on the fact that $\rho(k)\lesssim k$ for scattering by star-shaped obstacles to absorb $O(k^{-1})$ high-frequency components in the PML solution when extended to $\mathbb{R}^d$. 

In contrast, Informal Theorem~\ref{itheorem} allows general scatterers with $C^{p,1}$-regularity and $C^{p-1,1}$ coefficients truncated using a Cartesian PML and provides optimal preasymptotic error estimates regardless of the growth of $\rho(k)$.

\medskip

\noindent {\bf Context and novelty of Informal Theorems~\ref{itheorempfem} its rigorous analog Theorem~\ref{t:mainhpFEM} }

\smallskip

It was first shown in~\cite{MeSa:10,melenk2011wavenumber} that if the solution operator is polynomially bounded in $k$ and one studies scattering by a sound-soft obstacle with analytic boundaries, then~\eqref{e:pInformalThreshold} is sufficient to guarantee~\eqref{e:qo}. This has since been generalised in~\cite{LSW3, LSW4,GLSW1,BeChMe:24} with the state-of-the-art results in~\cite{GaMeSp:26} allowing for smooth coefficients, with Gevrey-$\sigma$ boundaries, interfaces, and coefficients at boundaries. However, to the best of the author's knowledge, no $p$ or $hp$-FEM analysis was available in the presence of truncation to a rectangle. Informal Theorem~\ref{itheorempfem} provides the analog of the results of~\cite{GaMeSp:26} in the presence of Cartesian truncation; in particular proving that the $p$- and $hp$-FEM with Cartesian truncation do not suffer from the pollution effect under these assumptiosn.

\section{Precise description of the setting and the main resutls}
\subsection{The motivating scattering problem and its approximation using an absorbing layer}

We consider scattering by a bounded open obstacle $\Omega_-\subset \mathbb{R}^d$ with  connected complement, $\Omega_+:=\mathbb{R}^d\setminus \overline{\Omega_-}$: given $f\in L^2_{\rm comp}(\overline{\Omega_+})$, find $u\in H^1_{\rm loc}(\overline{\Omega_+})$ such that
\begin{equation}
\label{e:edp}
\begin{gathered}
-k^{-2}\operatorname{div}( A\nabla u) -\tfrac{i}{2}(b\cdot k^{-1}\nabla u +k^{-1}\operatorname{div}(bu))-n u=f\text{ in }\Omega_+,\\
(\mathcal{B}u)|_{\Gamma_+\cup \Gamma_{\rm p}}=0,\qquad (k^{-1}\partial_r-i)u=o_{r\to \infty}(r^{\frac{1-d}{2}})\end{gathered}
\end{equation}
where $\Gamma_+ := \partial\Omega_+=\Gamma_{\textup{hard}}\sqcup \Gamma_{\textup{soft}} $ with $\Gamma_{\textup{hard}}$, $\Gamma_{\textup{soft}}$, and $\Gamma_{\rm p}$ are $C^{1,1}$ hypersurfaces with $\Gamma_{\rm p}\cap \Gamma_+=\emptyset$, $A,b,n\in \overline{C^{0,1}}(\Omega_+\setminus \Gamma_{\rm p})$, and
$(\mathcal{B}u)|_{\Gamma_{\textup{soft}}}= u$ in the sound-soft case and $(\mathcal{B}u)|_{\Gamma_{\textup{hard}}}= \nu\cdot (Ak^{-1}\nabla u+\tfrac{i}{2}bu)$, with $\nu$ the normal to $\Gamma_{\rm hard}$ in the sound-hard case, and
$$
\mathcal{B}u|_{\Gamma_{\rm p}}= \nu\cdot (A_+k^{-1}\nabla u_++\tfrac{i}{2}b_+u_+-A_-k^{-1}\nabla u_--\tfrac{i}{2}b_-u_-),
$$
with $\nu$ the normal to $\Gamma_{\rm p}$ and here, and throughout the text $(\cdot )_{\pm}$ denote restrictions from either side of $\Gamma_{\rm p}$. 

We assume further that $A$ is a symmetric, positive-definite matrix with real coefficients that equals the identity outside a compact set, 
$n$ is a real-valued function that equals one outside a compact set, and $b$ is real valued in supported in a compact set. Here, a function $u\in \overline{C^{r,1}}(V)$ if $u\in C^{r,1}(V)$ and 
$$
\|\partial^\alpha u\|_{L^\infty(V)}<\infty,\qquad \text{for all }\alpha\in\mathbb{N}^d,\, |\alpha|\leq r+1,
$$
(i.e., $u$ is $C^{r,1}$ ``up to the boundary").
%
Under these assumptions, the solution to \eqref{e:edp} exists and is unique; see \cite[\S4.2]{GSAN} and the references therein.

Our motivating problem is when the Sommerfeld radiation condition is approximated using an absorbing layer with Cartesian truncation: let $R_{\tr,i}>R_{\start,i}$, $i=1,\dots, d$ and $Q_{\star} := \prod_{i=1}^d(-R_{\star,i},R_{\star,i})$, $\star\in \{ \tr,\start\}$ such that $Q_{\start}$ contains
$\Omega_-\cup\Gamma_{\rm p}\cup \supp (A-I)  \cup \supp b\cup \supp (n-1)$. We truncate the problem~\eqref{e:edp} to the computational domain $\Omega:=\Omega_+\cap Q_{\tr}$ and apply the finite-element method to the problem:~given $f\in L^2(\Omega)$, find $u\in H^1(\Omega)$ such that
\begin{equation}
\label{e:PML1}
\begin{gathered}
P_ku:=-k^{-2}\operatorname{div}(A_\theta\nabla u)-\tfrac{i}{2} (b_\theta\cdot k^{-1}\nabla u+k^{-1}\operatorname{div}(b_\theta u))-n_\theta u=f\text{ in }\Omega,\\
\nu \cdot(2k^{-1}A\nabla u+ib u)|_{\Gamma_{\rm hard}}=0,\, u|_{\Gamma_{\rm soft}}=0,\\
\nu \cdot(2k^{-1}A_+\nabla u_++ib_+ u_+)|_{\Gamma_{\rm p}}= \nu \cdot(2k^{-1}A_-\nabla u_-+ib_- u_-)|_{\Gamma_{\rm p}}\qquad u|_{\partial Q_{\tr}}=0,
\end{gathered}
\end{equation} 
where  $A_\theta, b_\theta, n_\theta\in \overline{C^{0,1}}(\Omega\setminus \Gamma_{\rm p})$ are equal $A$, $b$, and $n$ (respectively) in $Q_{\start}$, $\Re A_{\theta}$ is symmetric positive definite,
\begin{equation}
\label{e:oddEvenPML}
\begin{gathered}
\partial_{x_r}^{2m+1}A_\theta^{rr}|_{|x_r|=R_{\tr,r}}= \partial_{x_r}^{2m+1} A_\theta^{ij}|_{|x_r|=R_{\tr,r}}= \partial_{x^r}^{2m+1}b_\theta^i|_{|x_r|=R_{\tr, r}}= \partial_{x_r}^{2m+1}n_\theta|_{|x_r|=R_{\tr, r}}=0,\qquad m=0,1,2,\dots \\
\partial_{x^r}^{2m} A_\theta^{ir}|_{|x_r|=R_{\tr,r}}=\partial_{x^r}^{2m} b_\theta^r|_{|x_r|=R_{\tr, r}}=0,\qquad m=0,1,\dots.
\end{gathered}
\end{equation}
For the precise definition $A_\theta$, $b_\theta$, $n_\theta$ when using a Cartesian PML, we refer to~\cite{AGS3}. One important feature of this approximation is that, when the data $f$ is away from the PML region, the difference between the solutions of \eqref{e:edp} and \eqref{e:PML1} (measured away from the PML region) is exponentially small in $k$ and $\min_i(R_{\tr,i}-R_{\start,i})$ \cite{AGS3}.

\begin{remark}
    The easiest way to achieve~\eqref{e:oddEvenPML} in practice is to assume that the Cartesian scaling functions are linear near boundary of $Q_{\tr}$. In this case
\begin{equation*}
\begin{gathered}
(\supp \partial_{x_r}A_\theta^{rr}\cup \supp \partial_{x_r} A_\theta^{ij}
\cup \supp \partial_{x^r}b_\theta\cup \supp \partial_{x_r}n_\theta)\cap \{|x_r|=R_{\tr,r}\}=\emptyset, \\
(\supp A_\theta^{ir}\cup \supp  b_\theta^r)\cap\{|x_r|=R_{\tr, r}\}=\emptyset.
\end{gathered}
\end{equation*}
and hence~\eqref{e:oddEvenPML} holds.
\end{remark}

\subsection{Quadratic forms and the Galerkin approximation} 
Define
\begin{gather*}
    \cH:=\big\{u\in H_k^1(\Omega)\,:\, u|_{\Gamma_{\rm soft}}=0,\,u|_{\partial Q_{\tr}}=0\big\},\\
\|u\|_{\cH}^2:=\|u\|_{L^2(\Omega)}^2+\|k^{-1}\nabla u\|_{L^2(\Omega)}^2=:\|u\|_{H_k^1(\Omega)}^2.
\end{gather*}
and the sesquilinear formm $a_k:\cH\times \cH\to \mathbb{C}$ by
\begin{equation}
    \label{e:quadratic}
    a_k(u,v):= \langle \tilde{A} k^{-1}\nabla u,k^{-1}\nabla v\rangle_{L^2(\Omega)} -\tfrac{i}{2}(\langle \tilde{b}\cdot k^{-1}\nabla u,v\rangle_{L^2(\Omega)} -\langle u,\bar{\tilde{b}}\cdot k^{-1}\nabla v\rangle_{L^2(\Omega)})-\langle \tilde{n} u,v\rangle_{L^2(\Omega)},
\end{equation}
where $\tilde{A},\tilde{b},\tilde{n}\in \overline{C^{0,1}}(\Omega\setminus \Gamma_{\rm p})$.

\begin{definition}[$C^{p+1}$ Cartesian compatible  Helmholtz form]
We say that $a_k$ in~\eqref{e:quadratic} is a \emph{  $C^{p+1}$  Cartesian compatible Helmholtz form } if $\Gamma_{\rm p},\Gamma_+\in C^{p,1}$, $\tilde{A},\tilde{b},\tilde{n}\in \overline{C^{p-1,1}}(\Omega\setminus \Gamma_{\rm p})$, $\tilde{A}$ is symmetric,
\begin{equation}
\label{e:gardingSymbol}
\inf_{k>k_0}\inf_{\substack{x\in \Omega,\xi\in \mathbb{R}^d.\\ |\xi|=1}}\Re\sum_{ij}\tilde{A}^{ij}\xi_i\xi_j>0, \qquad \text{for all }k_0>0,
\end{equation}
there is $\theta\in\mathbb{R}$ such that 
\begin{equation} \label{e:singleDomain}
 \Im e^{i\theta}(\nu\cdot\tilde{A})|_{\Gamma_{\rm hard}\cup \Gamma_{\rm p}}=0,\qquad \Im e^{i\theta}(\nu \cdot\tilde{b})|_{\Gamma_{\rm hard}\cup \Gamma_{\rm p}}=0,
\end{equation}
and for $r=1\,\dots, d$, $i,j\in \{1,\dots,d\}\setminus \{r\}$
\begin{equation}
\label{e:oddEven}
\begin{gathered}
\partial_{x_r}^{2m+1}\tilde{A}^{rr}|_{|x_r|=R_{\tr,r}}= \partial_{x_r}^{2m+1} \tilde{A}^{ij}|_{|x_r|=R_{\tr,r}}= \partial_{x^r}^{2m+1}\tilde{b}^i|_{|x_r|=R_{\tr, r}}= \partial_{x_r}^{2m+1}\tilde{n}|_{|x_r|=R_{\tr, r}}=0,\qquad m\leq \tfrac{p-2}{2} \\
\partial_{x^r}^{2m} \tilde{A}^{ir}|_{|x_r|=R_{\tr,r}}=\partial_{x^r}^{2m} \tilde{b}^r|_{|x_r|=R_{\tr, r}}=0,\qquad m\leq \tfrac{p-1}{2}.
\end{gathered}
\end{equation}

We say that $a_k$ is a \emph{$C^\infty$ Helmholtz form} if it is a $C^{p+1}$ Helmholtz form for all $p$. 
\end{definition}
\begin{remark}
    Note that we tacitly allow $\tilde{A}$, $\tilde{b}$, and $\tilde{n}$ to depend on $k$ and use the convention that when we say, for example, that $\tilde{A}\in \overline{C^{r,1}}(\Omega\setminus \Gamma_{\rm p})$, then the norm in $\overline{C^{r,1}}(\Omega\setminus \Gamma_{\rm p})$ is uniformly controlled for $k>k_0$ and any $k_0>0$. 
\end{remark}

\begin{definition}[Invertibility]
We say that $a_k$ is invertible if 
\begin{equation}
\label{e:rho}
\rho(a_k):=\sup_{0\neq u\in \cH}\inf_{0\neq v\in \cH}\frac{\|u\|_{\cH}\|v\|_{\cH}}{|a_k( u,v) |}<\infty.
\end{equation}
\end{definition}
Note that $\rho(a_k)<\infty$ implies invertibility of the operator $P_k:\cH\to \cH^*$ defined by $a_k$ since~\eqref{e:gardingSymbol} implies that for all $k_0>0$ there are $c,C>0$ such that for $k>k_0$ and $u\in \cH$,
\begin{equation}
\label{e:gaarding}
\Re a_k(u,u)\geq c\|u\|_{\cH}^2-C\|u\|_{L^2(\Omega)}^2,
\end{equation}
and hence that $P_k$ is Fredholm index 0. Moreover, $\|P_k^{-1}\|_{\cH^*\to \cH}=\rho(a_k)$. 

\begin{definition}[Galerkin approximation]
Given  a closed subspace $V\subset \cH$, a \emph{Galerkin approximation of $u\in \cH$} is an element $u_h\in V$ such that 
\begin{equation}
\label{e:galerkinDef}
a_k( u_h,w_h) =a_k(u,w_h)\quad \tfa w_h\in V.
\end{equation}
\end{definition}

 \subsection{Gevrey-type regularity assumptions}

 Recall the definition of the Gevrey-$\sigma$ class.

 \begin{definition}[Gevrey-$\sigma$ class]\label{d:Gevrey_class}
     Let $\sigma \geq 1$. A function $g\in C^\infty(\Omega)$ is \emph{Gevrey class $G^\sigma(\Omega)$} with constant $M$ if for every compact $K \subset \Omega$ and every $\gamma \in \mathbb{N}^{d}$
     \beq\label{e:Gevrey}
     \sup_{x\in K}|\partial^\gamma g(x)| \leq M^{|\gamma|+1} (\gamma!)^\sigma.
     \eeq
     Here, again we tacitly allow $g$ to depend on $k>0$ so long as $M$ is uniform in $k$.
 \end{definition}

 Note that a Gevrey-$1$ function is analytic; thus the Gevrey class of functions can be seen as an intermediate regularity class between the classes of $C^{\infty}$ functions and analytic functions.

 \begin{definition}[Gevrey-$\sigma$ hypersurface]
     A hypersurface $\Gamma$ is Gevrey-$\sigma$ if for every point $x_0\in \Gamma$ there is a neighbourhood $U$ of $x_0$, an orthogonal matrix $O$, 
     and an open set $V\subset\mathbb{R}^d$ a neighbourhood of $0$ and $\psi:U\to V$ a $G^\sigma$ diffeomorphism such that 
     $$
     \psi(U\cap \Gamma)=\big\{(x',0)\,:\,x'\in\mathbb{R}^{d-1},\, (x',0)\in V\big\}. 
     $$
 \end{definition}

 \begin{definition}[Gevrey-$\sigma$ at a hypersurface $\Gamma$]\label{d:Gev_at_Gamma}
 Let $\sigma\geq 1$, $\Gamma \subset \overline{\Omega}$ a smooth, closed hypersurface and $u\in \overline{C^\infty}(\Omega\setminus \Gamma)$. A function $u$ is Gevrey-$\sigma$ at $\Gamma$ if for all connected components, $\Omega_i$ of $\Omega\setminus \Gamma$, there is $M>0$ such that for all $\gamma\in\mathbb{N}^d$
 \beqs
 \sup_{x\in\Gamma}|\partial^\gamma (u|_{\Omega_i}) (x)|\leq M^{|\gamma|+1}(\gamma!)^{\sigma}.
 \eeqs
 \end{definition}


\subsection{Piecewise polynomial spaces}

Given a triangulation $\mathcal{T}$, a reference element $\widehat{T}$, and element maps $\{\mathcal{F}\}_{T\in \mathcal{T}}$, the space of mapped polynomials of degree $p$ on triangulation $\mathcal{T}$ is defined by 
$$ V^p(\mathcal{T},\{\mathcal{F}_T\}_{T\in \mathcal{T}}):= \big\{ 
v\in H^1(\Omega) \, :\, \text{ for all }  T \in \cT, \, v|_T\circ \mathcal{F}_T \in \mathbb{P}^p(\widehat{T})
\big\}.
$$
We consider $C^p$ 
simplicial, 
affine-conforming triangulation, $\mathcal{T}$ of $\Omega$, where the notions of ``$C^p$, and ``affine-conforming" are defined in~\cite[Appendix A]{GSAN}. These definitions correspond, roughly speaking, to 
$\mathcal{T}$ consisting of curved elements with $C^p$  element maps from a reference simplex, and 
a compatibility condition on neighbouring element maps ensuring that there exist non-trivial globally $H^1$ mapped polynomials (i.e., ensuring that $V^p(\mathcal{T},\{\mathcal{F}_T\}_{T\in \mathcal{T}})$ is not the zero function).
For $\sigma\geq 1$, we also use the notion of $G^\sigma$ simplicial, affine-conforming triangulation, $\mathcal{T}$ of $\Omega$ in the sense of ~\cite[Definition B.7]{GaMeSp:26} (roughly speaking, $\mathcal{T}$ consists of curved elements with  Gevrey-$\sigma$ element maps from a reference simplex). 

Throughout the text, we work with the following space of piecewise polynomials:
$$
\cV_{\mathcal{T}}^p:= V^p(\mathcal{T},\{\mathcal{F}_T\}_{T\in \mathcal{T}})\cap \mathcal{H},
$$
and let $h(\mathcal{T})$ to be an upper bound for the diameter of any element of the triangulation.

\subsection{Statement of the main results}

\begin{theorem}[Preasymptotic error estimates for the $h$-FEM]\label{t:mainhFEM}
Let $k_0,\Upsilon>0$, $p\geq 1$,  and $a_k$ be a $C^{p+1}$ Cartesian compatible Helmholtz form.
Then there exist $c$, $C> 0$ such that
for all $k >k_0$, 
and all $C^{p+1}$ simplicial,  affine-conforming triangulations $\cT$ with constant $\Upsilon$, if 
\beq\label{e:thresholds}
h(\cT)k+ ((h(\cT)k)^{2p}\rho(a_k)\leq c,
 \eeq
 and 
 \[
 \partial \Omega\cup \Gamma_{\rm p} \subset \bigcup_{T\in\cT} \partial T
 \]
 then for all $u\in \cH$ and $0\leq j\leq p$, the Galerkin approximation of $u$ in $V_{\mathcal{T}}^p$ exists and satisfies
 \beqs
 \|u-u_h\|_{H^{1-j}_k(\Omega)} \leq C((h(\cT)k)^{j}+ (h(\cT)k)^{p}\rho(a_k)) \min_{w_h \in \mathcal{V}^p_{\cT}}\|u-w_h\|_{H^1_k(\Omega)}.
 \eeqs
 \end{theorem}
\begin{theorem}[$k$-uniform quasi-optimality of both the $hp$-FEM and the $p$-FEM]\label{t:mainhpFEM}
Let $d\leq 3$,  $\sigma \geq  1$, $\varepsilon, k_0,\Upsilon>0$, $a_k$ be a $C^\infty$ Cartesian compatible Helmholtz form such that $\Gamma_{\rm p}$ and $\Gamma_+$ are Gevrey-$\sigma$, $\tilde{A}$, $\tilde{b}$, and $\tilde{n}$ Gevrey-$\sigma$ at both $\Gamma_{\rm p}$ and $\Gamma_+$, there is $\theta\in\mathbb{R}$ such that for all $\alpha\in\mathbb{N}^d$, 
\begin{equation} \label{e:highDomain}
\partial_x^\alpha (\Im e^{i\theta}\tilde{A})|_{\Gamma_+\cup \Gamma_{\rm p}}=0,\quad \partial_x^\alpha(\Im e^{i\theta}\tilde{b})|_{\Gamma_+\cup \Gamma_{\rm p}}=0,\quad \partial_x^\alpha( \Im e^{i\theta}\tilde{n})|_{ \Gamma_+\cup \Gamma_{\rm p}}=0,
\end{equation}
and $K\subset (0,\infty)$ be such that 
\beq\label{e:polyBound}
\sup_{k\in K}\frac{\log \rho(a_k)}{\log (2+k)}<\infty.
\eeq

Then there exist $C$, $C_\textup{qo}, h_0 > 0$ such that
for all $k \in K \cap [k_0,\infty)$, 
and all $G^\sigma$ simplicial,  affine-conforming triangulations $\cT$ with constant $\Upsilon$, if 
\beq\label{e:thresholds2}
0<h(\cT)<h_0, \qquad \qquad  \frac{h(\cT)k}{p} \leq C, \qquad\qquad p\geq 1 + \varepsilon\log k,
 \eeq
 and 
 \[
 \partial \Omega\cup \Gamma_{\rm p} \subset \bigcup_{T\in\cT} \partial T
 \]
 then for all $u\in \cH$ the Galerkin approximation of $u$ in $V_{\mathcal{T}}^p$ exists and satisfies
 \beqs
 \|u-u_h\|_{\cH} \leq C_\textup{qo} \min_{w_h \in \mathcal{V}^p_{\cT}}\|u-w_h\|_{H^1_k(\Omega)}.
 \eeqs
 \end{theorem}

 \begin{remark}
If the triangulation is quasi-uniform 
then the dimension of $\cV_\mathcal{T}^p$ is proportional to $\big(p/h(\mathcal{T})\big)^d$. Thus Theorem \ref{t:mainhpFEM} shows that there exist piecewise-polynomial spaces with dimension $\sim k^d$ for which the Galerkin approximation is $k$-uniformly quasi-optimal.
 \end{remark}

\begin{remark}[Polynomial boundedness of the solution operator occurs at ``most" frequencies]\label{r:polyBound}
The bound \eqref{e:polyBound} is equivalent to $\rho(a_k)$ being polynomially bounded in $k$ for $k\in K$. Furthermore, 
given $\delta,k_0>0$, there exists $K\subset [k_0,\infty)$ with the measure of $[k_0,\infty)\setminus K$ less than $\delta$ such that \eqref{e:polyBound} holds for $k\in K$. 
To see this, recall that 
(i) the solution of the PML problem \eqref{e:PML1} exists and is unique for all but finitely-many values of $k$ -- this is a consequence of well-posedness for sufficiently-large $k$ \cite{AGS3} and Fredholm theory (showing well-posedness for all but a discrete set of $k$s),
(ii) by~\cite{AGS3} the PML solution operator inherits the bound on the scattering solution operator for sufficiently-large $k$, and 
(iii) the  scattering solution operator is polynomially bounded for ``most" $k$ (in the sense above) 
by \cite{LSW1}.
\end{remark}

 \subsection{Ideas of the proof}

The proofs of Theorem~\ref{t:mainhFEM} and~\ref{t:mainhpFEM} are adapted respectively from those of~\cite[Theorem 6.21]{GSAN} (see also~\cite{GS3}) and~\cite[Theorem 1.5]{GaMeSp:26} and are given in Sections~\ref{s:hFEM} and~\ref{s:hpFEM} respectively. 

The main difference between those proofs and the present paper is the nature of the boundary of $Q_{\tr}$. Specifically, the corners of $Q_{\tr}$ do not allow for a direct applications of the functional calculus methods introduced in~\cite{GS3} and used in~\cite{GaMeSp:26}. 

To overcome this, we use the condition~\eqref{e:oddEven}, which guarantees that we can extend a $C^{p+1}$ Cartesian compatible Helmholtz form, $a_k$, to a quadratic form, $\underline{a}_k$, on a torus corresponding to an elliptic operator having regularity shifts up to $H^{p+1}$. This lift is constructed in Section~\ref{s:auxilliary}. 

Crucially, eigenfunctions of the self-adjoint part of the Helmholtz form, $\cP_k$, lift by odd reflection to eigenfunctions of the self-adjoint part of $\underline{a}_k$, $\underline{\cP}_k$, and hence to functions that are $H^{p+1}$ on the torus. This allows us to use the elliptic projection argument in~\cite[Theorem 6.15]{GSAN} with spaces that are compatible with this odd extension and hence to complete the proof of Theorem~\ref{t:mainhFEM}.

As in previous proofs of quasioptimality for the $hp$-FEM, the proof of Theorem~\ref{t:mainhpFEM} employs the well known Schatz duality argument and an estimate on the adjoint approximability constant,
$$
\eta(a_k):=\|(I-\Pi_{\cV_{\mathcal{T}}^p})\cR^*\|_{L^2\to \cH},
$$
where $\Pi_{\cV_{\mathcal{T}}^p}$ denotes the $H_k^1\to H_k^1$ orthogonal projector.
This estimate is then obtained by splitting $\cR^*u$ into a `high-frequency' part with good estimates and a 'low-frequency' part that is very well approximated. 

As in the proof of Theorem~\ref{t:mainhFEM}, lifting to $\underline{a}_k$ allows us to work with a Helmholtz form satisfying the assumptions of~\cite[Theorem 1.5]{GaMeSp:26}. (In fact, the form is even simpler since there is no truncation boundary.) We can then, almost directly, use the proof of that theorem to establish Theorem~\ref{t:mainhpFEM}.

\section{An auxiliary form}
\label{s:auxilliary}

In this section, we define $P_k:L^2(\Omega)\to L^2(\Omega)$ to be the unbounded operator defined by $a_k$ with its maximal domain and, setting $\Re a_k:\cH\times \cH\to \mathbb{C}$, 
$$
\Re a_k(u,v):=\tfrac{1}{2}\big(a_k(u,v)+\overline{a_k(v,u)}\big),
$$
define $\cP_k:L^2(\Omega)\to L^2(\Omega)$ to be the Friedrichs extension of $\Re a_k$.

The goal of this section is to find an auxiliary operator, $\underline{P}_k$, on a torus containing $\Omega$  whose action on a certain subspace can be identified with that of $P_k$ and whose coefficients are regular. This will be achieved using a reflection argument -- the conditions~\eqref{e:oddEven} then guarantee that a $C^{p+1}$ Cartesian compatible Helmholtz form lifts to an elliptic operator on the torus with $C^{p-1,1}$ coefficients. 

\subsection{Definition of the operators}
Let $\underline{Q}:= \mathbb{R}^d/ \Lambda_4$, where for $m\in\mathbb{N}$,  $\Lambda_m:=\prod_{i=1}^dmR_{i,\tr}\mathbb{Z}$. For convenience, we take the fundamental domain to be $\prod_{i=1}^d (-R_{i,\tr},3R_{i,\tr})$ and identify $\Omega$ with the corresponding subset of $\underline{Q}$. 

\begin{figure}
    \centering
    \definecolor{pmlfill}{RGB}{225,237,247}
\definecolor{pmlblue}{RGB}{41,93,130}
\definecolor{interfacebrown}{RGB}{170,79,24}
\definecolor{obstaclegray}{RGB}{98,101,105}
\begin{tikzpicture}[
  x=1cm,y=1cm,
  font=\small,
  line cap=round,line join=round,
  interface/.style={draw=interfacebrown,line width=.8pt},
  unscaled/.style={draw=black!55,line width=.45pt,dash pattern=on 2pt off 1.5pt},
  seam/.style={draw=black!65,line width=.6pt,dash pattern=on 3pt off 2pt},
  leader/.style={draw=black!65,line width=.45pt},
  periodicone/.style={draw=pmlblue,line width=.9pt,
    postaction={decorate},decoration={markings,
      mark=at position .5 with {\arrow{Stealth[length=2.1mm,width=1.5mm]}}}},
  periodictwo/.style={draw=pmlblue,line width=.9pt,
    postaction={decorate},decoration={markings,
      mark=at position .5 with {\arrow{Stealth[length=2.1mm,width=1.5mm]}},
      mark=at position .5 with {\arrow{Stealth[length=2.1mm,width=1.5mm]}}}},
  pics/pmlcell/.style={code={
    \fill[pmlfill] (0,0) rectangle (1,1);
    \fill[white] (.08,.08) rectangle (.92,.92);
    \draw[unscaled] (.08,.08) rectangle (.92,.92);
    \draw[interface] (.49,.51) ellipse [x radius=.375,y radius=.37];
    \filldraw[fill=obstaclegray,draw=black!85,line width=.6pt]
      plot[domain=0:360,samples=121,variable=\t,smooth]
      ({.49+.28*(1+.12*cos(3*\t)+.08*sin(2*\t))*cos(\t)},
       {.51+.29*(1+.12*cos(3*\t)+.08*sin(2*\t))*sin(\t)})
      -- cycle;
  }}
]

\node[font=\bfseries] at (2.7,6.22) {(a) Original computational domain};
\node[font=\bfseries] at (10.2,6.22) {(b) Odd reflection to the torus};
\node at (2.7,5.82) {$\Omega=Q_{\rm tr}\setminus\overline{\Omega_-}$};
\node at (10.2,5.82) {$\underline Q=\mathbb R^2/(4R_1\mathbb Z\times4R_2\mathbb Z)$};

\begin{scope}[scale=5.4]
  \pic[transform shape] {pmlcell};
\end{scope}
\draw[black!85,line width=.9pt] (0,0) rectangle (5.4,5.4);
\node[text=pmlblue] at (2.7,5.18) {PML};
\node[anchor=west] at (.65,4.65) {$\Omega$};
\node[anchor=south west,fill=white,inner sep=1.5pt] at (.50,.50) {$Q_{\rm st}$};
\node[text=white] at (2.65,2.75) {$\Omega_-$};
\draw[leader] (3.70,3.75) -- (4.48,4.02);
\node[anchor=west,inner sep=2pt] at (4.48,4.02) {$\Gamma_+$};
\draw[leader] (3.98,4.24) -- (4.55,4.70);
\node[anchor=west,text=interfacebrown,inner sep=2pt] at (4.5,4.70) {$\Gamma_{\rm p}$};
\node at (2.7,-.49) {$u=0\quad\text{on }\partial Q_{\rm tr}$};

\draw[-{Stealth[length=2.4mm,width=1.7mm]},line width=.8pt]
  (5.78,2.70) -- (7.10,2.70);
\node[anchor=south] at (6.44,2.91) {$E_{\rm odd}$};

\begin{scope}[shift={(7.5,0)},scale=2.7]
  \pic[transform shape] {pmlcell};
\end{scope}
\begin{scope}[shift={(12.9,0)},scale=2.7,xscale=-1]
  \pic[transform shape] {pmlcell};
\end{scope}
\begin{scope}[shift={(7.5,5.4)},scale=2.7,yscale=-1]
  \pic[transform shape] {pmlcell};
\end{scope}
\begin{scope}[shift={(12.9,5.4)},scale=2.7,xscale=-1,yscale=-1]
  \pic[transform shape] {pmlcell};
\end{scope}

\draw[seam] (10.2,0) -- (10.2,5.4);
\draw[seam] (7.5,2.7) -- (12.9,2.7);

\node[fill=pmlfill,inner sep=0.5pt,font=\footnotesize] at (8.85,.115) {$u$};
\node[fill=pmlfill,inner sep=0.5pt,font=\footnotesize] at (11.55,.115) {$-u\circ r_1$};
\node[fill=pmlfill,inner sep=0.5pt,font=\footnotesize] at (8.85,5.285) {$-u\circ r_2$};
\node[fill=pmlfill,inner sep=0.5pt,font=\footnotesize] at (11.55,5.285) {$u\circ r_1\circ r_2$};
\draw[periodicone] (7.5,0) -- (7.5,5.4);
\draw[periodicone] (12.9,0) -- (12.9,5.4);
\draw[periodictwo] (7.5,0) -- (12.9,0);
\draw[periodictwo] (7.5,5.4) -- (12.9,5.4);
\foreach \x/\lab in {7.5/{-R_1},10.2/{R_1},12.9/{3R_1}} {
  \draw[black!60,line width=.45pt] (\x,0) -- (\x,-.08);
  \node[anchor=north,font=\footnotesize] at (\x,-.12) {$\lab$};
}
\foreach \y/\lab in {0/{-R_2},2.7/{R_2},5.4/{3R_2}} {
  \draw[black!60,line width=.45pt] (12.9,\y) -- (12.98,\y);
  \node[anchor=west,font=\footnotesize] at (13.02,\y) {$\lab$};
}
\node[font=\footnotesize] at (10.2,-.70) {Matching outer edges are identified.};

\filldraw[fill=pmlfill,draw=black!45,line width=.4pt]
  (.15,-1.42) rectangle (.50,-1.21);
\node[anchor=west,font=\footnotesize] at (.63,-1.315) {PML collar};
\filldraw[fill=obstaclegray,draw=black!85,line width=.4pt]
  (3.02,-1.42) rectangle (3.37,-1.21);
\node[anchor=west,font=\footnotesize] at (3.50,-1.315) {removed obstacle};
\draw[interface] (6.68,-1.315) -- (7.18,-1.315);
\node[anchor=west,font=\footnotesize] at (7.30,-1.315) {internal interface};
\draw[seam] (10.36,-1.315) -- (10.86,-1.315);
\node[anchor=west,font=\footnotesize] at (10.98,-1.315) {glued seam};
\end{tikzpicture}
    \caption{Schematic of the reflection procedure producing $\underline{\Omega}$ and $E_{\rm odd}u$.}
    \label{fig:reflect}
\end{figure}
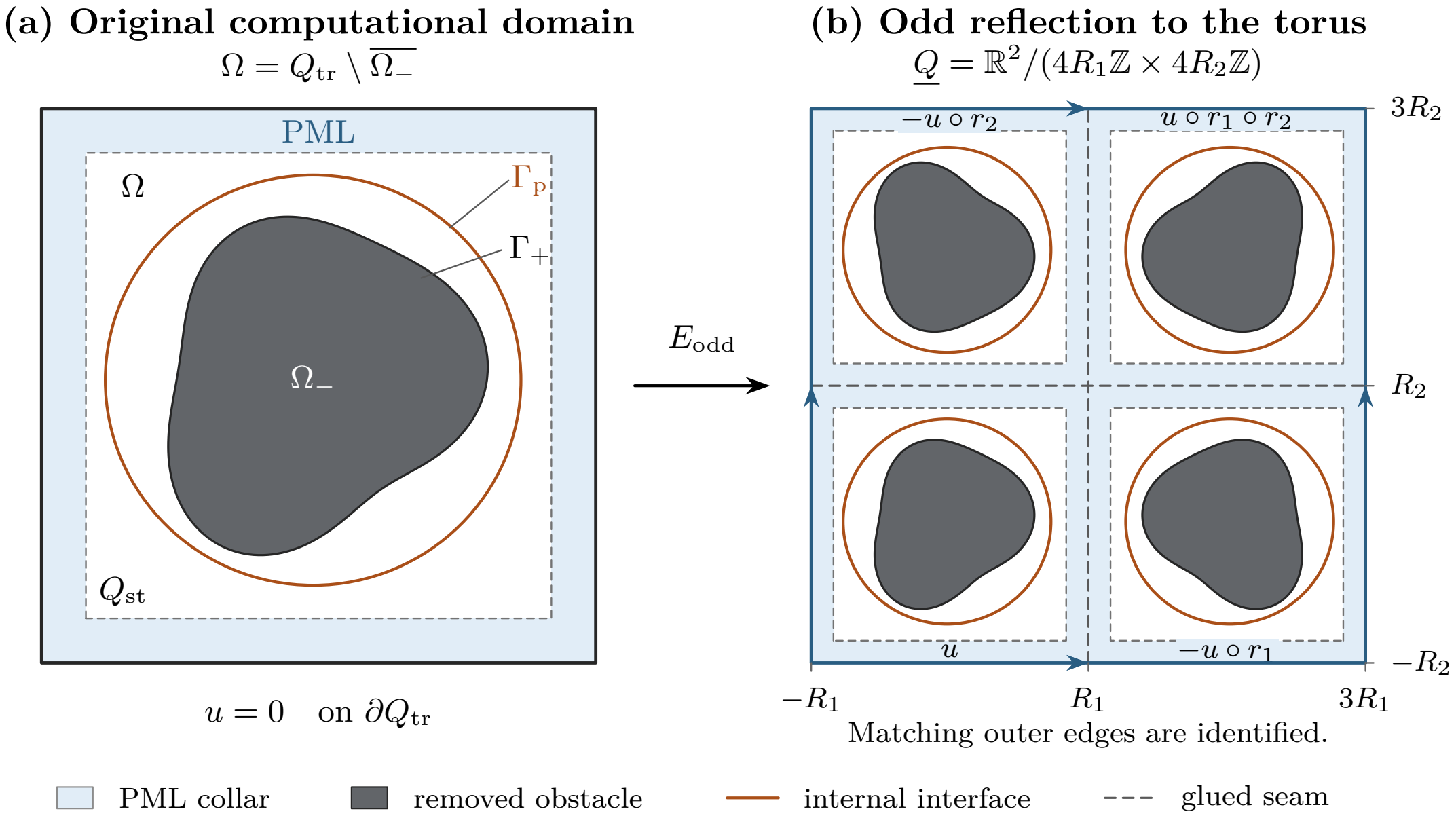

Define also the reflection maps $r_\ell:\underline{Q}\to \underline{Q}$ by
$$
r_\ell(x_1,\dots,x_\ell,\dots, x_d):=(x_1,\dots,2R_{\ell, \tr} -x_\ell,\dots, x_d)
$$
and for $\vec{n}\in \mathbb{Z}^d$, 
$$
r_{\vec{n}}= r_1^{n_1}\circ \dots \circ r_d^{n_d}. 
$$
Next, fro $U\in\{ \Omega_-,\Gamma_+,\Gamma_{\rm p},\Gamma_{\rm hard}, \Gamma_{\rm soft}\}$, define
    \begin{gather}\label{e:setExtend}\underline{U}:=\Big( \bigcup_{\vec{n}\in\{0,1\}^d}r_{\vec{n}}(\Omega_-)\Big)\big/ \Lambda_4,\end{gather}
    and set $\underline{\Omega}:=\underline{Q}\setminus \overline{\underline{\Omega}}_-$.
Extend $\tilde{A},\tilde{b}$, and $\tilde{n}$ to $\underline{\Omega}$ so that and
\begin{equation}\label{e:coefficientExtend}
\begin{gathered}
\underline{A}|_{\overline{\Omega}}=\tilde{A},\quad \underline{b}|_{\overline{\Omega}}=\tilde{b},\quad \underline{n}|_{\overline{\Omega}}=\tilde{n},\\
\underline{A}^{ij}(r_{\ell}(x))=(-1)^{\delta_i(\ell)+\delta_j(\ell)}\underline{A}^{ij}(x),\qquad \underline{b}^{i}(r_{\ell}(x))=(-1)^{\delta_i(\ell)}\underline{b}^{i}(x),\qquad \underline{n}(r_\ell(x))=\underline{n}(x).
 \end{gathered}\end{equation}
    Define the extension operator $E_{\rm odd}:L^2(\Omega)\to L^2(\underline{\Omega})$ by
    $$
    E_{\rm odd}u(x)=u(x),\, x\in \Omega,\qquad E_{\rm odd}u(r_\ell(x))=-u(x),$$
    and notice that $E_{\rm odd}(\cH)\subset H^1(\underline{\Omega})$. 
    Finally, define 
    \begin{gather*}
    \underline{\mathcal{H}}:=\big\{ u\in H^1(\underline{\Omega})\,:\, u|_{\underline{\Gamma}_{\rm soft}}=0\big\},
    \end{gather*}
    and $\underline{a}_k:\underline{\mathcal{H}}\times \underline{\mathcal{H}}\to\mathbb{C}$ by 
    \begin{equation}
    \label{e:extendedForm}
    \underline{a}_k(u,v):=\langle \underline{A} k^{-1}\nabla u,k^{-1}\nabla v\rangle_{L^2(\underline{\Omega})} -\tfrac{i}{2}(\langle \underline{b}\cdot k^{-1}\nabla u,v\rangle_{L^2(\underline{\Omega})} -\langle u,\bar{\underline{b}}\cdot k^{-1}\nabla v\rangle_{L^2(\underline{\Omega})})-\langle \underline{n} u,v\rangle_{L^2(\underline{\Omega})},
        \end{equation}
        and let $\underline{\cP}_k$ denote the Friedrichs extension of $\Re \underline{a}_k$ and $\underline{P}_k$ the operator defined by $\underline{a}_k$ with its maximal domain. (See Figure~\ref{fig:reflect} for a schematic of this reflection procedure.)

        Our first goal is to study how $\underline{P}_k$, $\underline{P}_k^*$ and $\underline{\cP}_k$ act on the subspace of odd functions,
    \begin{gather*}
    \underline{\cH}_{0,{\rm odd}}:=\{u\in L^2(\underline{\Omega})\,:\, u(r_\ell(x))=-u(x),\, \ell=1,\dots,d\}.
    \end{gather*}
    To do this, let $\Pi_{\rm odd}:L^2(\underline{\Omega})\to \underline{\cH}_{0,\rm odd}$  denote the orthogonal projector.
    \begin{lemma}
    \label{l:projector}
    For $u\in L^2(\underline{\Omega})$, define
    $$
    \tilde{\Pi}_{\rm odd}u(x)= 2^{-d}\sum_{\vec{n}\in \{0,1\}^d}(-1)^{\sum_{i=1}^dn_i}u(r_{\vec{n}}(x)).
    $$
    Then, $\Pi_{\rm odd}=\tilde{\Pi}_{\rm odd}.$
    \end{lemma}
    \begin{proof}
    We first check that $\tilde{\Pi}_{\rm odd}$ preserves $\underline{\cH}_{0,\rm odd}$. 
        Suppose that $u\in \underline{\cH}_{0,\rm odd}$. Then,
        $$
        \tilde{\Pi}_{\rm odd}u(x)=2^{-d}\sum_{\vec{n}\in \{0,1\}^d}(-1)^{\sum_{i=1}^dn_i}u(r_{\vec{n}}(x))=2^{-d}\sum_{\vec{n}\in \{0,1\}^d}u(x)=u(x). 
        $$
        
        Next, we show that $\tilde{\Pi}_{\rm odd}L^2(\underline{\Omega})\subset \underline{\cH}_{0,\rm odd}.$ Indeed, for $\ell\in \{1,\dots, d\}$, since $r_\ell^2(x)=x$, 
        $$
        \tilde{\Pi}_{\rm odd}u(r_\ell(x))= 2^{-d}\sum_{\vec{n}\in \{0,1\}^d}(-1)^{\sum_{i=1}^dn_i}u(r_{\vec{n}}(r_\ell(x)))=-\tilde{\Pi}_{\rm odd}u(x).
        $$

        Finally, we show that $\tilde{\Pi}_{\rm odd}^*=\tilde{\Pi}_{\rm odd}$. Indeed, since $r_{\vec{n}}(\underline{\Omega})=\underline{\Omega}$ and $r_{\vec{n}}^2(x)=x$, 
        \begin{align*}
            \langle \tilde{\Pi}_{\rm odd}u,v\rangle_{\underline{\Omega}} &= 2^{-d}\sum_{\vec{n}\in \{0,1\}^d}(-1)^{\sum_{i=1}^d n_i}\int_{\underline{\Omega}} u(r_{\vec{n}}(x))\overline{v}(x)dx\\
            &=2^{-d}\sum_{\vec{n}\in \{0,1\}^d}(-1)^{\sum_{i=1}^d n_i}\int_{\underline{\Omega}} u(y)\overline{v}(r_{\vec{n}}(y))dy\\
            &=\langle u,\tilde{\Pi}_{\rm odd}v\rangle_{\underline{\Omega}}.
        \end{align*}
        This completes the proof since $\tilde{\Pi}_{\rm odd}$ is a self-adjoint projector onto $\underline{\cH}_{0,\rm odd}$. 
        \end{proof}

        \begin{lemma}\label{l:domains}
            Suppose that $a_k$ is a Cartesian compatible Helmholtz form. Then,  $\mathcal{D}(\underline{P}_k)=\mathcal{D}(\underline{P}_k^*)=\mathcal{D}(\underline{\cP}_k)$ and
            \begin{equation}
            \label{e:DunderP}
           \mathcal{D}(\underline{P}_k)=\Bigg\{ u\in \underline{\cH}\,:\, \begin{gathered}u\in H^2(\underline{\Omega}\setminus \underline{\Gamma}_{\rm p}),\,  \nu\cdot\big(2\underline{A}k^{-1}\nabla u +i\underline{b}u\big)|_{\underline{\Gamma}_{ \rm hard}}=0\\
           \nu\cdot\big(2\underline{A}_+k^{-1}\nabla u_+ +i{\underline{b}}_+u\big)|_{\underline{\Gamma}_{ \rm p}}=\nu\cdot\big(2\underline{A}_-k^{-1}\nabla u_- +i{\underline{b}}_-u\big)|_{\underline{\Gamma}_{ \rm p}}\end{gathered}\Bigg\}.
            \end{equation} 
        \end{lemma}
        \begin{proof}
        Notice that by~\eqref{e:singleDomain}, 
        $$
        \nu\cdot(2\underline{A}k^{-1}\nabla u +i\underline{b}u)|_{\Gamma_{\rm hard}}=0 \qquad \Leftrightarrow\qquad  \nu \cdot( 2\bar{\underline{A}}k^{-1}\nabla u +i\bar{\underline{b}}u)|_{\Gamma_{\rm hard}}=0,
        $$
        and similarly for the restrictions to $\Gamma_{\rm p}$. 
        Therefore, the equalities~\eqref{e:DunderP} follow from standard local elliptic regularity statements (see e.g.~\cite[6.30,6.31]{GSAN} or~\cite[Theorems 4.7, 4.18, 4.20]{Mc:00} ), the facts that 
        $\underline{\Gamma}_-,\underline{\Gamma}_{\rm p}\in C^{1,1}$, $\underline{A},\underline{b},\underline{n}\in \overline{C^{0,1}}(\underline{\Omega}\setminus \underline{\Gamma}_{\rm p})$, and $\Re \underline{A}^{ij}\xi_i\xi_j\geq c|\xi|^2$. 
        \end{proof}

        \begin{lemma}
        \label{l:commute}
            Suppose that $a_k$ is a Cartesian compatible Helmholtz form. For each of $B\in\{\underline{P}_k,\underline{P}_k^*,\underline{\cP}_k\}$,  $\Pi_{\rm odd}:\mathcal{D}(B)\to \mathcal{D}(B)$ and for $u\in D(B)$
            $$
            \Pi_{\rm odd}B u= B \Pi_{\rm odd}u.
            $$
            In particular, $B$ orthogonally decomposes onto $\underline{\cH}_{0,\rm odd}\oplus \underline{\cH}_{0,\rm odd}^{\perp}$. 
        \end{lemma}
        \begin{proof}
            By Lemmas~\ref{l:projector}, \ref{l:domains} and the definitions~\eqref{e:coefficientExtend} of $\underline{A}$, $\underline{b}$, and ~\eqref{e:setExtend} of $\underline{\Gamma}_{\rm hard}$, and $\underline{\Gamma}_{\rm p}$, $\Pi_{\rm odd}\mathcal{D}(B)\subset \mathcal{D}(B)$. Moreover, $\mathcal{D}(B)\cap \underline{\cH}_{0,\rm odd}$ is dense in $\underline{\cH}_{0,\rm odd}$.

            We now show that $\Pi_{\rm odd}B=B\Pi_{\rm odd}$. 

            First, using the definition of the extended coefficients~\eqref{e:coefficientExtend} for $u\in \mathcal{D}(B)\cap \underline{\cH}_{0,\rm odd}$, $Bu\in \underline{\cH}_{0,\rm odd}$. Hence, $(I-\Pi_{\rm odd})B\Pi_{\rm odd}=0$. 
            
            Suppose now that $u\in  \mathcal{D}(B)\cap \underline{\cH}_{0,\rm odd}^\perp$ and $v\in \mathcal{D}(B^*)\cap \underline{\cH}_{0,\rm odd}$. Then,
            $$
            \langle Bu,v\rangle =\langle Bu,\Pi_{\rm odd}v\rangle=\langle u,B^*\Pi_{\rm odd}v\rangle=\langle u,\Pi_{\rm odd}B^*v\rangle=0.
            $$
            Now, since $ \mathcal{D}(B^*)\cap \underline{\cH}_{0,\rm odd}$ is dense in $\underline{\cH}_{0,\rm odd}$, this implies $\Pi_{\rm odd}B(I-\Pi_{\rm odd})=0$ and hence $\Pi_{\rm odd}B=B\Pi_{\rm odd}$ as claimed.
            
        \end{proof}
        
\subsection{Identification of $P_k$ with actions on $\underline{\cH}_{0,\rm odd}$}

        Next, we identify $P_k$ with the action of $\underline{P}_k$ on $\underline{\cH}_{0,\rm odd}$. 
        \begin{lemma}
           Suppose that $a_k$ is a Cartesian compatible Helmholtz form. For each of $B\in \{P_k,P_k^*,\cP_k\}$, 
            \begin{equation}
            \label{e:DP}
           \mathcal{D}(B)=\Bigg\{ u\in {\cH}\,:\, \begin{gathered}u\in H^2({\Omega}\setminus {\Gamma}_{\rm p}),\,  \nu\cdot\big(2\tilde{A}k^{-1}\nabla u +i{\tilde{b}}u\big)|_{{\Gamma}_{ \rm hard}}=0\\
           \nu\cdot\big(2\tilde{A}_+k^{-1}\nabla u_+ +i{\tilde{{b}}}_+u\big)|_{{\Gamma}_{ \rm p}}=\nu\cdot\big(2\tilde{A}_-k^{-1}\nabla u_- +i{\tilde{{b}}}_-u\big)|_{{\Gamma}_{ \rm p}}\end{gathered}\Bigg\},
            \end{equation}
        \end{lemma}
        \begin{proof}
        Let $u\in \mathcal{D}(P_k)$. Then, for all $v\in \cH$, 
        $$
        |a_k(u,v)|\leq C\|v\|_{L^2(\Omega)}. 
        $$

        We claim that for all $\tilde{v}\in \underline{\cH}$, 
        \begin{equation}
        \label{e:domainClaim}
        |\underline{a}_k(E_{\rm odd}u,\tilde{v})|\leq C\|\tilde{v}\|_{L^2(\underline{\Omega})},
        \end{equation}
        and hence that $E_{\rm odd}u\in \mathcal{D}(\underline{P}_k)$ from which the lemma follows.

            First, let 
            $\tilde{v}\in \mathcal{D}(\underline{P}_k^*)$. Then, since $E_{\rm odd}:\cH\to \underline{\cH}\cap \underline{\cH}_{0,\rm odd}$ is surjective, there is $v\in \cH$ such that $E_{\rm odd}v=\Pi_{\rm odd}\tilde{v}$ and $\|v\|_{L^2(\Omega)}\leq C\|\tilde{v}\|_{L^2(\underline{\Omega})}$. Next, by Lemma~\ref{l:commute},  $\Pi_{\rm odd}\underline{P}_k^*=\underline{P}_k^*\Pi_{\rm odd}$, and hence
            $$
            \underline{a}_k(E_{\rm odd}u,\tilde{v})=\underline{a}_k(E_{\rm odd}u,\Pi_{\rm odd}v)=\underline{a}_k(E_{\rm odd}u,E_{\rm odd}v)=2^da_k(u,v),
            $$
            from which~\eqref{e:domainClaim} follows for $\tilde{v}\in \mathcal{D}(\underline{P}_k^*)$. Density of $\mathcal{D}(\underline{P}_k^*)$ in $\underline{\cH}$ completes the proof of~\eqref{e:domainClaim} and hence of the lemma for $P_k$. 
            
            The proofs for $P_k^*$ and $\cP_k$ are nearly identical.
        \end{proof}
        
We can now identify $P_k$ with the action of $\underline{P}_k$ on $\mathcal{H}_{0,\rm odd}$. 
        \begin{lemma}
        \label{l:identify}
            Suppose that $a_k$ is a Cartesian compatible Helmholtz form. For each of $(B,\underline{B})\in \{(P_k,\underline{P}_k),(P_k^*,\underline{P}_k^*),(\cP_k,\underline{\cP}_k)\}$, 
            $$
            E_{\rm odd}B=\underline{B}E_{\rm odd}. 
            $$
        \end{lemma}
        \begin{proof}
            The claim follows from the fact that, by~\eqref{e:DunderP} and~\eqref{e:DP}, $E_{\rm odd}\mathcal{D}(B)= \mathcal{D}(\underline{B})\cap \cH_{0,\rm odd}$ and the definitions $a_k$ and $\underline{a}_k$. 
        \end{proof}

\section{Proof of Theorem~\ref{t:mainhFEM}}
\label{s:hFEM}

We start by proving a regularity statement fo $\psi(\cP_k)$. 
\begin{lemma}
\label{l:regularityPsi1}
Let $\psi\in C_c^\infty(\mathbb{R})$ and suppose that $a_k$ is a $C^{p+1}$ Cartesian compatible Helmholtz form. Then for all $ k_0>0$ there is $C>0$ such that for $k>k_0$,
    $$
    \|E_{\rm odd}\psi(\cP_k)\|_{L^2(\Omega\setminus \Gamma_{\rm p})\to H_k^{p+1}(\underline{\Omega}\setminus\underline{\Gamma}_{\rm p})}\leq C.
    $$
\end{lemma}
\begin{proof}
Since $a_k$ is a  $C^{p+1}$ Cartesian compatible  Helmholtz form, $\underline{A},\underline{b},\underline{n}\in \overline{C^{p-1,1}}(\underline{\Omega}\setminus \underline{\Gamma}_{\rm p})$ and hence, by~\cite[Theorems 6.30, 6.31]{GSAN}, for $0\leq j\leq p-1$,
\begin{equation}
\label{e:regularity}
\begin{aligned}
\|u\|_{H_k^{j+2}(\underline{\Omega}\setminus \underline{\Gamma}_{\rm p})}\leq C\big(\|\underline{\cP}_k u\|_{H_k^{j}(\underline{\Omega}\setminus \Gamma _p)}+\|u\|_{\underline{\cH}}\big),\\
\|u\|_{H_k^{j+2}(\underline{\Omega}\setminus \underline{\Gamma}_{\rm p})}\leq C\big(\|\underline{P}_k u\|_{H_k^{j}(\underline{\Omega}\setminus \Gamma _p)}+\|u\|_{\underline{\cH}}\big),\\
\|u\|_{H_k^{j+2}(\underline{\Omega}\setminus \underline{\Gamma}_{\rm p})}\leq C\big(\|P^*_k u\|_{H_k^{j}(\underline{\Omega}\setminus \Gamma _p)}+\|u\|_{\underline{\cH}}\big).
\end{aligned}
\end{equation}
\begin{remark}
To check that $\underline{A},\underline{b},\underline{n}\in \overline{C^{p-1,1}}(\underline{\Omega}\setminus \underline{\Gamma}_{\rm p})$, observe that~\eqref{e:oddEven} implies that derivatives of order up to $p-1$ of $\underline{A},\underline{b},\underline{n}$ have no jumps at $\partial Q_{\tr}$.
\end{remark}

Thus, a simple induction as in~\cite[Step 2 of the proof of Theorem 6.21]{GSAN} implies that for $\psi_1\in C_c^\infty(\mathbb{R})$, 
\begin{equation}
\label{e:liftedregularity}
\|\psi_1(\underline{\cP}_k)\|_{L^2(\underline{\Omega})\to H_k^{p+1}(\underline{\Omega}\setminus \underline{\Gamma}_p)}\leq C.
\end{equation}

 Then, by Lemmas~\ref{l:commute} and~\ref{l:identify}
\begin{align*}
\|E_{\rm odd}\psi(\cP_k)\|_{L^2(\Omega\setminus \Gamma_{\rm p})\to  H_k^{p+1}(\underline{\Omega}\setminus \underline{\Gamma}_{\rm p})}&=\|\psi(\underline{\cP}_k)E_{\rm odd}\|_{L^2(\Omega\setminus \Gamma_{\rm p})\to  H_k^{p+1}(\Omega\setminus \Gamma_{\rm p})}\\
&\leq \|\psi(\underline{\cP}_k)\|_{L^2(\underline{\Omega}\setminus \underline{\Gamma}_p)\to  H_k^{p+1}(\underline{\Omega}\setminus \underline{\Gamma}_p)}\leq C,
\end{align*}
as claimed.
\end{proof}

\medskip

\begin{proof}[Proof of Theorem~\ref{t:mainhFEM}]
    To prove Theorem~\ref{t:mainhFEM}, we apply~\cite[Theorem 6.15]{GSAN} with 
    $$
    \cY=\cY_j:=\big\{u\in \cH\,:\, E_{\rm odd}u\in H_k^{j}(\underline{\Omega}\setminus \underline{\Gamma}_{\rm p})\big\},\qquad 0\leq j\leq p+1,\qquad \cY_{-1}:=\cH^*
    $$
    and 
     $$
    \cZ:=\big\{u\in \cH\,:\, E_{\rm odd}u\in H_k^{p+1}(\underline{\Omega}\setminus \underline{\Gamma}_{\rm p})\big\}=\cY_{p+1},$$
    
    Notice that 
    $$
    \{ u\in \overline{C^\infty(\Omega)}\cap \cH\,:\, \supp U\cap \partial Q_{\tr}=\emptyset\}\subset \cY_j,\qquad -1\leq j
    $$
    and hence 
    $$
  \|u\|_{H_k^{-j}(\Omega)}\leq  \|u\|_{\cY_j^*},\qquad 0\leq j
    $$  
    so that it is enough to prove FEM estimates in $\cY_j^*$. 
    
    To do this, we first follow the proof of~\cite[Theorem 6.21]{GSAN} but replace step 2 by Lemma~\ref{l:regularityPsi1} to see that there is $\psi\in C_c^\infty(\mathbb{R})$ such that, with $S:=\psi(\cP_k)$, 
    $$
    a_S(u,v):= a_k(u,v)+\langle Su,v\rangle
    $$
    is coercive on $\cH$ with coercivity constant uniformly bounded below and
    \begin{equation}
    \label{e:SBound}
    \|S\|_{\cZ^*\to \cZ}\leq C.
    \end{equation}

    It thus remains to estimate 
    $$
    \|(I-\Pi_{\cV^p_{\cT}})\mc{R}_S\|_{\cZ\to \cH}\,\text{and } \|(I-\Pi_{\cV^p_{\cT}})\mc{R}^*\|_{\cY_j\to \cH},
    $$
    where $\mc{R}_S:=(P_k+S)^{-1}$, and $\mc{R}:=P_k^{-1}$. 

    For this, first recall that
    $$
    \mc{R}=\mc{R}_S+\mc{R}S\mc{R}_S.
    $$
    Hence,
    \begin{equation} \label{e:resolventDifference}
    \mc{R}^*=\mc{R}_S^*+\mc{R}_S^*S\mc{R}^*.
    \end{equation}

    Now, we claim that for $-1\leq j\leq p-1$, 
    \begin{equation}
    \label{e:RS}
    \|\mc{R}_S\|_{\cY_j\to H_k^{j+2}(\Omega\setminus \Gamma_{\rm p})}+\|\mc{R}^*_S\|_{\cY_j\to H_k^{j+2}(\Omega\setminus \Gamma_{\rm p})}\leq C. 
    \end{equation}

    The case $j=-1$ follows directly from coercivity of $P_k+S$. Therefore, we need to consider only $j\geq 0$.
    
    Observe that
    $$
    (\underline{P}_k+\psi(\underline{\cP}_k))E_{\rm odd}\mc{R}_Su= E_{\rm odd}u,
    $$
    and hence, by~\eqref{e:regularity} and~\eqref{e:liftedregularity}
    \begin{align*}
    \|E_{\rm odd}\mc{R}_Su\|_{H_k^{j+2}(\underline{\Omega}\setminus \underline{\Gamma}_{\rm p})}&\leq C(\|E_{\rm odd}u\|_{H_k^{j}(\underline{\Omega}\setminus \underline{\Gamma}_{\rm p})}+\|\psi(\underline{\cP}_k)E_{\rm odd}\mc{R}_Su\|_{H_k^{j}(\underline{\Omega}\setminus \underline{\Gamma}_{\rm p})}+\|E_{\rm odd}\mc{R}_Su\|_{\underline{\cH}})\\
    &\leq C\|u\|_{\cY_j}. 
    \end{align*}
    Similarly, since
    $$
    (\underline{P}_k^*+\psi(\underline{\cP}_k))E_{\rm odd}\mc{R}_S^*u=E_{\rm odd} u,
    $$
    we obtain
    \begin{align*}
    \|E_{\rm odd}\mc{R}^*_Su\|_{H_k^{j+2}(\underline{\Omega}\setminus \underline{\Gamma}_{\rm p})} 
    &\leq C\|u\|_{\cY_j},
    \end{align*}
    which implies~\eqref{e:RS}.

    Combining~\eqref{e:SBound} with ~\eqref{e:resolventDifference},~\eqref{e:RS} and the estimates
    $$
    \|(I-\Pi_{\cV^p_{\cT}})\|_{H^{j+1}_k(\Omega\setminus \Gamma_{\rm p})\cap\cH\to H^1_k(\Omega)}\leq C(hk)^{j},\qquad 0\leq j\leq p,
    $$
    from~\cite[Lemma D.15]{AGS2}
    and
    $$
    \|\cR^*\|_{\cH^*\to \cH}=\rho(a_k),
    $$
    we have for $-1\leq j\leq p-1$, 
    $$
    \|(I-\Pi_{\cV^p_{\cT}})\cR_S\|_{\cZ\to \cH}\leq C(hk)^{p},\quad \|(I-\Pi_{\cV^p_{\cT}})\cR^*\|_{\cY_j\to \cH}\leq C((hk)^{j+1}+C(hk)^p\rho)
    $$
    Together with the uniform coercivity of $a_S$ and~\cite[Theorem 6.15]{GSAN}, this completes the proof. 
\end{proof}

\section{Proof of Theorem~\ref{t:mainhpFEM}}
\label{s:hpFEM}
In this section, we adapt the arguments from~\cite{GaMeSp:26} to the setting of a Cartesian PML. The key idea is to lift the proof to the operator $\underline{P}_k$. 

We work with the norms
$$
\|u\|_{H_k^p(\underline{\Omega}\setminus \underline{\Gamma}_{\rm p})}^2:=\sum_{\ell=0}^p\frac{1}{(\ell !)^{2\sigma}}|u|_{H_k^\ell(\underline{\Omega}\setminus \underline{\Gamma}_{\rm p})}^2,\qquad |u|_{H_k^\ell(\underline{\Omega}\setminus \underline{\Gamma}_{\rm p})}^2:=\sum_{|\alpha|=\ell}\Big(\frac{\ell!}{\alpha!}\Big)^{\sigma}\|(k^{-1}\partial)^\alpha u\|_{L^2(\underline{\Omega}\setminus \underline{\Gamma}_{\rm p})}^2,
$$
when $k=1$, we simply write $\|u\|_{H^p(\underline{\Omega}\setminus \underline{\Gamma}_{\rm p})}$ and $|u|_{H^p(\underline{\Omega}\setminus \Gamma_{\rm p})}$.

\medskip

\begin{proof}[Proof of Theorem~\ref{t:mainhpFEM}]
Without loss of generality, we assume that $\sigma>1$.

    By the standard Schatz duality argument (see e.g~\cite[Lemma 6.9]{GSAN}) it is enough to control
    $$
    \|(I-\Pi_{\cV_{\mathcal{T}}^p})\cR^*\|_{L^2(\Omega)\to H_k^1(\Omega)}. 
    $$
    For this, we use the fact that 
    $$
    E_{\rm odd}\cR^*=\underline{\cR}^*E_{\rm odd}.
    $$
    Notice that $\underline{P}_k$ may not be invertible, however, our assumptions, together with Lemma~\ref{l:commute} and~\ref{l:identify} guarantee that $\Pi_{\rm odd} \underline{P}_k\Pi_{\rm odd}$ is invertible on $\cH_{0,\rm odd}$ and hence that $\underline{\cR}^*E_{\rm odd}$ makes sense. 
    We claim that there are $\cL$, $\cH$ such that 
    $$
    \underline{\cR}^*E_{\rm odd}=\Pi_{\rm odd}(\cL+\cH),
    $$
    where for any $m$
    \begin{equation}
    \label{e:split}
    \|\cL\|_{L^2(\Omega)\to H^{m}(\underline{\Omega}\setminus \underline{\Gamma}_{\rm p})}\leq C^{m+1}\max\Big(\frac{k^{m}}{m^{\sigma m}} ,1\Big)\rho(a_k),\qquad \|\cH\|_{L^2(\Omega)\to H_k^2(\underline{\Omega}\setminus \underline{\Gamma}_{\rm p})}\leq C. 
    \end{equation}
    Once we have proved~\eqref{e:split}, the theorem follows from the estimate
    $$
    \big\|(I-\Pi_{\cV_{\cT}^p})u\big\|_{H_k^1(\Omega)}\leq C\Big(\frac{Ch k}{p+1}\Big)^{m-1}\Big(\frac{m^\sigma}{k}\Big)^m\|u\|_{H^m(\Omega\setminus \Gamma_{\rm p})},\qquad \frac{d}{2}<m\leq p+1,
    $$
    from~\cite[Theorem B.1]{GaMeSp:26}, the fact that $d\leq 3$, and an optimization in $m$ (see~\cite[Proof of Theorem 1.5 on page 18]{GaMeSp:26}.

    We now prove~\eqref{e:split}. Let $\{a_\alpha\}_{|\alpha|\leq 2}$ such that $a_\alpha$ are $G^{\sigma}$ at ${\Gamma}_{-}\cup {\Gamma}_{\rm p}$ and 
    $$
    {\cP}_k=\sum_{|\alpha|\leq 2} a_{\alpha}(x)(k^{-1}D_x)^{\alpha}=-k^{-2}\nabla \cdot  \Re {\tilde{A}}\nabla u-\tfrac{i}{2}(\Re{\tilde{b}}\cdot k^{-1}\nabla u+k^{-1}\operatorname{div}({\Re{\tilde{b}}}u))-\Re{\tilde{n}}u.
    $$

    Then, by~\cite[Lemma 5.1]{GaMeSp:26} there is a neighborhood $V$ of ${\Gamma}_+\cup {\Gamma_{\rm p}}$ and $\tilde{\tilde{A}},\tilde{\tilde{b}},\tilde{\tilde{n}}\in G^{\sigma}(V\setminus \Gamma_{\rm p})$ with $\tilde{\tilde{A}}$ real symmetric, positive definite, $\tilde{\tilde{b}}$ and $\tilde{\tilde{n}}$ real such that for $(\tilde{a},\tilde{\tilde{a}})\in\{ (\Re\tilde{A},\tilde{\tilde{A}}), (\Re\tilde{b},\tilde{\tilde{b}}), (\Re\tilde{n},\tilde{\tilde{n}})\},$

    $$
    \partial_{\nu}^j\tilde{\tilde{a}}|_{{\Gamma}_+}=\partial_{\nu}^j\tilde{a}|_{{\Gamma}_+},\qquad \partial_{\nu}^j\tilde{\tilde{a}}_{\pm}|_{{\Gamma}_{\rm p}}=\partial_{\nu}^j\tilde{a}_{\pm }|_{{\Gamma}_{\rm p}}
    $$
    for all $j$. 
    Define $\tilde{\tilde{A}}$, $\tilde{\tilde{b}}$ and $\tilde{\tilde{n}}$ real-valued so that 
    $$
    \sum_{|\alpha|\leq 2}\tilde{\tilde{a}}_{\alpha}(x)(k^{-1}D)^{\alpha}=-k^{-2}\nabla \cdot \tilde{\tilde{A}}\nabla u-\tfrac{i}{2}(\tilde{\tilde{b}}\cdot k^{-1}\nabla u +k^{-1}\operatorname{div}({\tilde{\tilde{b}}}u))-\tilde{\tilde{n}}u.
    $$

   Now, let $\chi\in \overline{G^{\sigma}}(V;[0,1])$ with $\supp (1-\chi)\cap ({\Gamma}_+\cup {\Gamma}_{\rm p})=\emptyset$ and $\supp \chi \cap \partial Q_{\tr}=\emptyset$, and define 
   $$
    \tilde{\tilde{\tilde{A}}}= \chi \tilde{\tilde{A}}+(1-\chi)I,\qquad \tilde{\tilde{\tilde{b}}}=\chi \tilde{\tilde{b}},\qquad \tilde{\tilde{\tilde{n}}}=\chi \tilde{\tilde{n}},
   $$
   and let $\tilde{a}:{\cH}\times {\cH}\to \mathbb{C}$
   $$
   \tilde{a}(u,v)=\langle \tilde{\tilde{\tilde{A}}}k^{-1}\nabla u,k^{-1}\nabla v\rangle -\tfrac{i}{2}(\langle \tilde{\tilde{\tilde{b}}}\cdot k^{-1}\nabla u,v\rangle -\langle u,\tilde{\tilde{\tilde{b}}}\cdot k^{-1}\nabla v\rangle )-\langle \tilde{\tilde{\tilde{n}}}u,v\rangle.
   $$
   Now, $\tilde{a}$ is a Cartesian compatible Helmholtz form and therefore we can define $\underline{\tilde{a}}$ as in Section~\ref{s:auxilliary}.

    Now, let $\tilde{\cP}$ be the Friedrichs extension of $\Re \tilde{a}$ and $\underline{\tilde{\cP}}$ that of $\Re \underline{\tilde{a}}$. Then $\tilde{\underline{\cP}}$ is a second order semiclassical elliptic differential operator in the sense of~\cite[Definition 2.2]{GaMeSp:26} and satisfies the assumption of~\cite[Lemma 2.6]{GaMeSp:26}. Indeed, notice that for $B\in \{\underline{\cP},\underline{\tilde{\cP}}\}$, and $u\in \mathcal{D}(B^N)$
    $$
    \|B^Nu\|_{L^2(\underline{\Omega})}\leq C_N\|u\|_{H_k^{2N}(\underline{\Omega}\setminus \underline{\Gamma}_{\rm p})},
    $$
    and repeated application of Green's formula implies that $\mathcal{D}(B^N)$ is determined by the derivatives of the coefficients of $B$ at $\underline{\Gamma_+}\cup\underline{\Gamma}_{\rm p}$.  Moreover, the elliptic regularity estimates~\eqref{e:regularity} imply that 
    $$
    \|u\|_{H_k^{2N}(\underline{\Omega}\setminus \underline{\Gamma}_{\rm p})}\leq C_N\sum_{j=0}^N \|B^ju\|_{L^2(\underline{\Omega})}\
    $$
    Moreover, by~\eqref{e:highDomain}, modulo terms vanishing to all orders at $\Gamma_+\cup \Gamma_{\rm p}$, there is $c\in\mathbb{C}$ such that  $P_k=c\cP_k$, and hence the same argument shows that $\mathcal{D}(P_k^N)=\mathcal{D}(\cP_k^N)=\mathcal{D}((P_k^*)^N)$ with compatible graph norms.

    We now recall that, by~\cite[Lemma 2.4]{GaMeSp:26} there is $\psi\in C_c^\infty$ such that, with $S:=\psi(\tilde{\underline{\cP}})$,  $\underline{P}_k+S$ is coercive and 
    $$
    \underline{\cR}^*E_{odd}=(\underline{P}^*_k+S)^{-1}E_{\rm odd}+(\underline{P}^*_k+S)^{-1}S\underline{\cR}^*E_{\rm odd}
    $$
    Let $\psi_1\in C_c^\infty$ with $\supp (1-\psi_1)\cap \supp \psi=\emptyset$ and define
    $$
    \cH:= (1-\psi_1(\tilde{\underline{\cP}}))\underline{\cR}^*E_{\rm odd},\qquad \cL:=\psi_1(\tilde{\underline{\cP}})\underline{\cR}^*E_{\rm odd}.
    $$
    Notice that, by Lemma~\ref{l:commute} (applied with $\tilde{a}_k$), $\cH=\Pi_{\rm odd}\cH$ and $\cL=\Pi_{\rm odd}\cL$. Hence, it is enough to prove ~\eqref{e:split}. 

    First, consider $\cH$. Then, since the only boundaries and interfaces occur at $\Gamma_+\cup \Gamma_{\rm p}$, we may apply~\cite[Lemma 2.6]{GaMeSp:26} with $\chi\equiv 1$ to see that for any $N$
    \begin{align*}
    \cH&=(1-\psi_1(\tilde{\underline{\cP}}))\underline{\cR}^*E_{\rm odd}\\
    &=(1-\psi_1(\tilde{\underline{\cP}}))\big((\underline{P}^*_k+S)^{-1}+(\underline{P}^*_k+S)^{-1}S\underline{\cR}^*\big)E_{\rm odd}\\
    &=(1-\psi_1(\tilde{\underline{\cP}}))(\underline{P}^*_k+S)^{-1}E_{\rm odd} +O(k^{-N}\rho(a_k))_{L^2\to H_k^N(\underline{\Omega}\setminus \underline{\Gamma}_{\rm p})}.
    \end{align*}
    Hence, coercivity of $\underline{P}_k+S$ together with $H_k^2 $  elliptic regularity for $\underline{P}_k^*$ implies
    $$
    \|\cH\|_{L^2(\underline{\Omega})\to H_k^2(\underline{\Omega}\setminus \Gamma_{\rm p})}\leq C(1+k^{-N}\rho(a_k)). 
    $$

    For $\cL$, observe that since $\tilde{\cP}$ has $G^\sigma$ coefficients~\eqref{e:split} follows from~\cite[Theorem 5.3]{GaMeSp:26}, which completes the proof.
\end{proof}
\section*{Acknowledgements}

Thanks to Euan A. Spence for many helpful discussions and reading a first draft of the article.
JG was supported by  ERC Synergy Grant PSINumScat (101167139), EPSRC grants EP/V001760/1 and EP/V051636/1, and  Leverhulme Research Project Grant RPG-2023-325.

ChatGPT version 6.2 Astra was used to proofread the document and to prepare Figure~\ref{fig:reflect}. The author assumes responsibility for all content.

\bibliographystyle{alpha}
\bibliography{references.bib}
\end{document}